\documentclass[11pt]{amsart}

\pdfoutput=1

\usepackage[T1]{fontenc}
\usepackage{lmodern}

\usepackage{esint,amssymb}
\usepackage{graphicx}
\usepackage{MnSymbol}
\usepackage{mathtools}
\usepackage[colorlinks=true, pdfstartview=FitV, linkcolor=blue, citecolor=blue, urlcolor=blue,pagebackref=false]{hyperref}
\usepackage{orcidlink}
\usepackage{microtype}

\usepackage{bm}
\usepackage{dsfont}
\usepackage{mathrsfs}
\usepackage{xcolor}

\usepackage{caption}

\newtheorem{proposition}{Proposition}
\newtheorem{theorem}[proposition]{Theorem}
\newtheorem{lemma}[proposition]{Lemma}
\newtheorem{corollary}[proposition]{Corollary}

\theoremstyle{remark}
\newtheorem{remark}[proposition]{Remark}

\theoremstyle{definition}

\numberwithin{equation}{section}
\numberwithin{proposition}{section}

\newcommand{\R}{\mathbb{R}}
\newcommand{\C}{\mathbb{C}}
\newcommand{\E}{\mathbb{E}}
\renewcommand{\P}{\mathbb{P}}

\newcommand{\ep}{\varepsilon}

\renewcommand{\le}{\leqslant}
\renewcommand{\ge}{\geqslant}

\renewcommand{\subset}{\subseteq}

\newcommand{\ov}{\overline}

\newcommand{\td}{\widetilde}

\newcommand{\Ll}{\left}
\newcommand{\Rr}{\right}

\newcommand{\1}{\mathbf{1}}

\newcommand{\mcl}{\mathcal}

\newcommand{\ga}{\gamma}
\newcommand{\de}{\delta}
\newcommand{\si}{\sigma}

\newcommand{\la}{\left\langle}
\newcommand{\ra}{\right\rangle}
\newcommand{\Id}{\mathrm{Id}}
\newcommand{\ii}{\mathbf{i}}
\newcommand{\tsp}{\mathsf{T}}
\newcommand{\op}{\mathrm{op}}
\newcommand{\F}{\mathrm{F}}
\newcommand{\Orth}{\mathrm{O}(3)}
\newcommand{\up}{\Omega_{\uparrow}}
\newcommand{\lmax}{\lambda_{\max}}
\newcommand{\lprod}{\lambda_{\mathrm{prod}}}
\newcommand{\lpk}[1]{\lambda_{\mathrm{prod}}^{(#1)}}

\DeclareMathOperator{\Tr}{Tr}

\DeclareMathOperator{\re}{Re}

\begin{document}

\author[Jean-Christophe Mourrat]{Jean-Christophe Mourrat\,\orcidlink{0000-0002-2980-725X}}
\address[Jean-Christophe Mourrat]{Department of Mathematics, ENS Lyon and CNRS, Lyon, France}

\subjclass[2010]{}
\date{}

\title[Entanglement depth in the quantum two-spin glass]{Extensive entanglement depth\\ in the quantum two-spin glass}

\begin{abstract}
We consider the mean-field quantum spin glass with $N$ sites in which every pair of sites interacts through all nine products of two Pauli matrices, with independent Gaussian couplings. We show that there exists a constant $c > 0$ such that, with high probability, the largest eigenvalue of the Hamiltonian exceeds the largest energy of a product state by at least $cN$. To prove this, we start from an arbitrary product state and apply a small rotation to every pair of sites. This increases the energy to first order in the size of the rotations; we bound this gain from below uniformly over the product states, and we show that the second-order correction is of the same order in $N$. We also show that allowing the sites to be entangled within blocks does not change the largest energy to leading order, as long as each block contains $o(N)$ sites. As a consequence, a state whose energy is within $cN/2$ of the largest eigenvalue cannot be a product of states that each involve fewer than $\de N$ sites, for some constant $\de > 0$.
\end{abstract}

\maketitle

%
%
%
%
%
%

\section{Introduction}
\label{s.intro}

We denote the Pauli matrices by
\begin{equation*}  
\si^1 :=
\begin{pmatrix}
0 & 1 \\ 1 & 0
\end{pmatrix},
\qquad
\si^2 :=
\begin{pmatrix}
0 & -\ii \\ \ii & 0
\end{pmatrix},
\qquad
\si^3 :=
\begin{pmatrix}
1 & 0 \\ 0 & -1
\end{pmatrix},
\end{equation*}
where $\ii$ denotes the imaginary unit. Let $N \ge 2$ be an integer. For every $i \in \{1,\ldots,N\}$ and $a \in \{1,2,3\}$, we denote by $\si_i^a$ the matrix of size $2^N$ that acts as $\si^a$ on the $i$-th factor of the tensor product $(\C^2)^{\otimes N}$, and as the identity on the other factors. Let $(g_{ij}^{ab})$ be independent standard Gaussian random variables, indexed by $1 \le i < j \le N$ and $a,b \in \{1,2,3\}$. We consider the random Hermitian matrix
\begin{equation}
\label{e.def.H}
H_N := \sqrt{\frac{2}{N-1}} \ \sum_{1 \le i < j \le N} \ \sum_{a,b = 1}^3 g_{ij}^{ab} \, \si_i^a \si_j^b.
\end{equation}
This is the Hamiltonian of a mean-field quantum spin glass with $N$ sites, which we call the quantum two-spin glass: every pair of sites interacts through all nine products of two Pauli matrices, with independent couplings.

We call \emph{state} any unit vector of $(\C^2)^{\otimes N}$, and we call $\la \psi, H_N \psi \ra$ the \emph{energy} of the state~$\psi$, where $\la \cdot \, , \cdot \ra$ denotes the standard inner product on $(\C^2)^{\otimes N}$, which we take to be antilinear in its first argument. A \emph{product state} is a state of the form $\omega_1 \otimes \cdots \otimes \omega_N$, where $\omega_1, \ldots, \omega_N$ are unit vectors of $\C^2$; a state that is not of this form is said to be \emph{entangled}. For every Hermitian matrix $H$ of size $2^N$, we define
\begin{equation}
\label{e.def.lambda}
\lmax(H) := \max_{\psi} \, \la \psi, H \psi \ra \quad \text{ and } \quad \lprod(H) := \max_{\Omega} \, \la \Omega, H \, \Omega \ra,
\end{equation}
where the first maximum is over all states $\psi$, and the second one is over all product states $\Omega$. Thus $\lmax(H)$ is the largest eigenvalue of $H$, while $\lprod(H)$ is the best lower bound on this eigenvalue that can be obtained by testing $H$ against product states. We clearly have $\lmax(H_N) \ge \lprod(H_N)$, and the normalization in \eqref{e.def.H} ensures that these two quantities are at most of order $N$, see \eqref{e.order.N} below. Our first main result states that their difference is of order $N$ as well.

\begin{theorem}[product states are not optimal]
\label{t.main}
There exist constants $c > 0$ and $C < +\infty$ such that, for every integer $N \ge 2$,
\begin{equation}
\label{e.main}
\P \Ll[ \lmax(H_N) \ge \lprod(H_N) + cN \Rr] \ge 1 - C e^{-N}.
\end{equation}
\end{theorem}

In words, with probability exponentially close to one, the largest eigenvalue of $H_N$ exceeds the largest energy of a product state by an amount proportional to the number of sites; in particular, every state whose energy is larger than $\lmax(H_N) - cN$ is then entangled. Since $-H_N$ has the same law as $H_N$, Theorem~\ref{t.main} applies equally to the lowest energies: with probability at least $1 - C e^{-N}$, the smallest eigenvalue of $H_N$ is smaller than the smallest energy of a product state by at least $cN$.

For comparison, suppose that we only keep the terms with $a = b = 3$ in~\eqref{e.def.H}. The resulting matrix is diagonal, and its diagonal entries are the energies of the Sherrington--Kirkpatrick model. Its largest eigenvalue is achieved by an element of the canonical basis of $(\C^2)^{\otimes N}$, which is a product state, so the two quantities in \eqref{e.def.lambda} coincide for this matrix. The gap between $\lmax(H_N)$ and $\lprod(H_N)$ in Theorem~\ref{t.main} is thus a quantum effect, which has no counterpart in this classical model.

The proof of Theorem~\ref{t.main} is constructive, and it yields a more precise statement, Proposition~\ref{p.improve}: with probability at least $1 - C e^{-N}$, for \emph{every} product state $\Omega$, applying to $\Omega$ a suitable small rotation of every pair of sites produces a state whose energy exceeds that of $\Omega$ by at least~$cN$. This proposition also gives an explicit value for the constant $c$, see \eqref{e.def.c}, which we have made no attempt to optimize.

Theorem~\ref{t.main} can also be phrased in terms of expectations. Since the random variable $\lmax(H_N) - \lprod(H_N)$ is nonnegative, it follows from \eqref{e.main} that its expectation is at least $cN (1 - C e^{-N})$. Conversely, a lower bound of order $N$ on this expectation implies that the difference itself is of order $N$ with probability exponentially close to one, because $\lmax(H_N)$ and $\lprod(H_N)$ concentrate around their expectations: by the Gaussian concentration inequality, see for instance \cite[Section~3.2]{anschuetz2025bounds}, for every $\ep > 0$, each of them differs from its expectation by more than $\ep N$ with probability at most $2 \exp(-\ep^2 N/18)$.

\subsection*{Products of entangled blocks} Theorem~\ref{t.main} implies that the states of near-maximal energy are entangled. Our second main result concerns the number of sites that must be entangled with one another in such states. Let $\pi$ be a partition of $\{1,\ldots,N\}$, whose elements we call \emph{blocks}. Up to a reordering of the tensor factors, we can identify $(\C^2)^{\otimes N}$ with the tensor product over $S \in \pi$ of the spaces $(\C^2)^{\otimes S}$, and we say that a state is a \emph{product over $\pi$} if, under this identification, it is of the form $\bigotimes_{S \in \pi} \psi_S$, where each $\psi_S$ is a unit vector of $(\C^2)^{\otimes S}$. For every integer $k \ge 1$, we say that a state is \emph{$k$-producible} if it is a product over a partition whose blocks all have at most $k$ elements. The sites of such a state may be entangled within each block, but not across different blocks. The $1$-producible states are the product states, and every state is $N$-producible. The \emph{entanglement depth} of a state is the smallest integer $k$ such that this state is $k$-producible. For every Hermitian matrix $H$ of size $2^N$, we define
\begin{equation}
\label{e.def.lpk}
\lpk{k}(H) := \max_{\psi} \, \la \psi, H \psi \ra,
\end{equation}
where the maximum is over all $k$-producible states $\psi$; this maximum is achieved, since the set of $k$-producible states is compact. We have
\begin{equation}
\label{e.monotone}
\lprod(H) = \lpk{1}(H) \le \lpk{2}(H) \le \cdots \le \lpk{N}(H) = \lmax(H).
\end{equation}
The energy of a statistical mixture of states is the corresponding average of the energies of these states, so the quantity $\lpk{k}(H)$ would not change if we also allowed for mixtures of $k$-producible states.

\begin{theorem}[products of entangled blocks]
\label{t.blocks}
For all integers $N \ge 2$ and $k \in \{1,\ldots,N\}$, the following holds with probability at least $1 - 2 (k/(eN))^k$:
\begin{equation}
\label{e.blocks}
\lpk{k}(H_N) \le \lprod(H_N) + 36 N \sqrt{\frac k N \log \Ll( \frac{eN}{k} \Rr)}.
\end{equation}
\end{theorem}

For $k = 1$, the inequality \eqref{e.blocks} holds trivially. For $k \ge 2$, the probability appearing in Theorem~\ref{t.blocks} is at least $1 - 2N^{-2}$, and it is exponentially close to one if $k$ is of order $N$. The second term on the right side of \eqref{e.blocks} is small compared with $N$ if and only if $k$ is small compared with $N$. Hence, allowing the sites to be entangled within blocks of size $o(N)$ does not change the largest energy to leading order: if $(k_N)_{N \ge 2}$ is a sequence of integers such that $1 \le k_N \le N$ and $k_N/N$ tends to zero, then the difference between $\lpk{k_N}(H_N)$ and $\lprod(H_N)$, divided by $N$, tends to zero in probability. Combining this with Theorem~\ref{t.main}, we obtain that a state of near-maximal energy cannot be $k$-producible unless $k$ is of order $N$.

\begin{corollary}[entanglement depth of the states of near-maximal energy]
\label{c.depth}
Let $c > 0$ be a constant for which the conclusion of Theorem~\ref{t.main} holds. There exist constants $\de \in (0,1]$ and $C < +\infty$ such that, for every integer $N \ge 2$, the following holds with probability at least $1 - C e^{-N/C}$: for every integer $k \in [1, \de N]$,
\begin{equation}
\label{e.depth}
\lpk{k}(H_N) \le \lmax(H_N) - \frac{cN}{2}.
\end{equation}
\end{corollary}

In words, with probability exponentially close to one, a state whose energy is larger than $\lmax(H_N) - cN/2$ is not a product over any partition whose blocks all have at most $\de N$ elements: such a state must entangle more than $\de N$ sites with one another, that is, its entanglement depth is larger than $\de N$.

\subsection*{Related work} The matrix $H_N$ is the case $p = 2$ of the quantum $p$-spin Hamiltonians studied in \cite{anschuetz2025bounds, baldwin2020quenched, bhattacharya2026parisi, erdos2014phase}, in which each term is a product of $p$ Pauli matrices attached to $p$ distinct sites, for some fixed integer $p \ge 2$.

For a product state $\Omega = \omega_1 \otimes \cdots \otimes \omega_N$, we have
\begin{equation}
\label{e.intro.classical}
\la \Omega, H_N \Omega \ra = \sqrt{\frac{2}{N-1}} \ \sum_{1 \le i < j \le N} \ \sum_{a,b = 1}^3 g_{ij}^{ab} \, x_i^a x_j^b,
\end{equation}
where $x_i^a := \la \omega_i, \si^a \omega_i \ra$, and each vector $x_i = (x_i^1, x_i^2, x_i^3)$ ranges over the unit sphere of $\R^3$ as $\omega_i$ ranges over the unit vectors of $\C^2$. The quantity $\lprod(H_N)$ is therefore the maximal energy of a classical spin glass, whose spins take values in the unit sphere of $\R^3$. It is shown in \cite{anschuetz2025bounds} that $\lprod(H_N)/N$ converges in probability to a constant as $N$ tends to infinity, and this constant is identified in \cite{bhattacharya2026parisi} by a formula of Parisi type. Since $\lmax(H_N) \ge \lprod(H_N)$, the formula obtained in \cite{bhattacharya2026parisi} provides us with an asymptotic lower bound on $\lmax(H_N)/N$, and Theorem~\ref{t.main} shows that this lower bound is not sharp. 

Theorem~\ref{t.main} may be contrasted with a general result of \cite{brandao2016product} on Hamiltonians that are sums of terms acting on two sites each. For such a Hamiltonian, if every site interacts with $D$ other sites, then the largest eigenvalue exceeds the largest energy of a product state by at most a multiple of $D^{-1/3}$ times the number of terms times the largest operator norm of a term; see \cite[Corollary~4]{brandao2016product}. For the matrix $H_N$, we have $D = N-1$, there are $N(N-1)/2$ terms, and their operator norms are typically of order $N^{-1/2}$, so this bound is at least of order $N^{7/6}$, and it gives no information at the scale $N$ of Theorem~\ref{t.main}.

When $p$ is sufficiently large, a statement analogous to Theorem~\ref{t.main} is already known. As observed in \cite{alghattas2026circuit}, it follows from the lower bound on the largest eigenvalue of the Hamiltonian obtained in \cite{anschuetz2025strongly} and the upper bound on the energy of product states obtained in \cite{anschuetz2025bounds}, since the ratio of these two bounds tends to infinity with~$p$. It is also shown in \cite[Proposition~3.6]{alghattas2026beyond} that, for $p$ sufficiently large, product states are outperformed by states obtained from one fixed product state by applying a rotation to every pair of sites, a construction that goes back to \cite{anshu2021improved} in the context of Hamiltonians on graphs of bounded degree. These arguments require $p$ to be large, and do not cover the case $p = 2$ considered here. Our proof of Theorem~\ref{t.main} also relies on rotations of pairs of sites, but we apply them to an arbitrary product state instead of a fixed one. Since the product states of largest energy depend on the couplings, the main task is then to obtain estimates that are uniform over the product states.

Statements analogous to Theorem~\ref{t.blocks} and Corollary~\ref{c.depth} are obtained in \cite[Corollary~1.5]{alghattas2026beyond}, for blocks whose size is at most of order $\log N$. More precisely, it is shown there that for every $p \ge 2$, the $k$-producible states do not improve on product states by an amount of order~$N$ as long as $2^k \log N/k = o(N)$; and that for $p$ sufficiently large, the states of near-maximal energy are not $k$-producible as long as $2^k/k \le L N/\log N$, for any fixed $L < +\infty$. For $p = 2$, Theorem~\ref{t.blocks} and Corollary~\ref{c.depth} show that these two properties hold for much larger blocks, of size $o(N)$ and of size at most~$\de N$ respectively. 

It is also shown in \cite[Corollary~1.3]{alghattas2026beyond} that for every $p \ge 2$, the states that can be prepared by a quantum circuit with $o(N^2/\log N)$ gates, that is, by applying successively to a fixed product state $o(N^2/\log N)$ unitary matrices that each act on at most two sites, do not improve on product states by an amount of order~$N$. The states that we use to prove Theorem~\ref{t.main} can be prepared with one gate per site and one gate per pair of sites, and they improve on product states by an amount of order $N$; see Proposition~\ref{p.improve} and the discussion that follows it. The threshold $N^2/\log N$ is thus optimal up to the logarithmic factor for $p = 2$ as well; for $p$ sufficiently large, this already follows from \cite[Proposition~3.6]{alghattas2026beyond}.

\subsection*{Outline of the proofs} We start with Theorem~\ref{t.main}. Let $\Omega$ be a product state. After a change of orthonormal basis of $\C^2$ at each site, we may assume that $\Omega$ is the state $\up$ in which all spins point up, that is, $\si_i^3 \up = \up$ for every $i$. In the new bases, the Hamiltonian is the sum over $i < j$ and $a,b$ of $K_{ij}^{ab} \, \si_i^a \si_j^b$, for some new couplings $K_{ij}^{ab}$, and the energy of $\up$ is the sum of the couplings $K_{ij}^{33}$ over $i < j$: it only involves one of the nine couplings attached to each pair of sites. In order to take advantage of the other couplings, we consider, for small $t > 0$, the state
\begin{equation}
\label{e.intro.psi}
\psi_t := \exp \Ll( \frac{\ii t}{2} \sum_{1 \le i < j \le N} A_{ij} \, \si_i^1 \si_j^1 \Rr) \up, \qquad \text{ where } \quad A_{ij} := \frac{K_{ij}^{12} + K_{ij}^{21}}{2}.
\end{equation}
Since the matrices $\si_i^1 \si_j^1$ commute with one another, the state $\psi_t$ is obtained from $\up$ by applying successively, for each pair of sites $i < j$, the unitary matrix $\exp(\ii t A_{ij} \, \si_i^1 \si_j^1/2)$, which we think of as a rotation of the pair of spins at $i$ and $j$. To first order in~$t$, the effect of these rotations is to correlate the spins: the quantities $\la \psi_t, \si_i^1 \si_j^2 \, \psi_t \ra$ and $\la \psi_t, \si_i^2 \si_j^1 \, \psi_t \ra$ vanish at $t = 0$, and they are both equal to $t A_{ij}$ up to terms of higher order in $t$, while the corresponding quantities for the seven other products $\si_i^a \si_j^b$ have no term of first order in $t$. Since $K_{ij}^{12}$ and $K_{ij}^{21}$ are the coefficients of $\si_i^1 \si_j^2$ and $\si_i^2 \si_j^1$ in the Hamiltonian, we find that the energy of $\psi_t$ is
\begin{equation}
\label{e.intro.expansion}
\sum_{1 \le i < j \le N} K_{ij}^{33} \ + \ 2 t \sum_{1 \le i < j \le N} A_{ij}^2 \ + \ R(t),
\end{equation}
where the remainder $R(t)$ is of order $t^2$ as $t$ tends to zero. For instance, for $N = 2$, there is a single rotation, and a direct computation shows that the energy of $\psi_t$ is exactly $K_{12}^{33} + 2 A_{12} \sin(t A_{12})$. The coefficients $A_{ij}$ in \eqref{e.intro.psi} are chosen so that the first-order term in \eqref{e.intro.expansion} is as large as possible, among all coefficients with the same sum of squares; see Remark~\ref{r.choice}. Since each coefficient $A_{ij}$ is of order $N^{-1/2}$, we expect this first-order term to be of order $tN$. Two points need to be addressed in order to turn this observation into a proof.

The first point is to show that the remainder $R(t)$ is at most of order $t^2 N$. This is not immediate, since each site is affected by $N-1$ rotations. For instance, the second derivative in $t$ of the energy of $\psi_t$ is bounded by a multiple of the operator norm of the Hamiltonian times the square of the operator norm of the sum over $i < j$ of $A_{ij} \, \si_i^1 \si_j^1$; but these two operator norms are of order $N$, so this would only give a bound of order $t^2 N^3$. Instead, we rely on two facts. First, the energy of a state $\psi$ is a quadratic form in the $3N$ vectors $\si_i^a \psi$, with a matrix $(K_{ij}^{ab})$ whose operator norm is of order one. Second, the rotations commute, so we can compute explicitly the matrices obtained by conjugating each $\si_i^a$ by the product of all the rotations. The energy of $\psi_t$ is the same quadratic form in the vectors obtained by applying these conjugated matrices to $\up$; and although each site is affected by $N-1$ rotations, the first two derivatives in $t$ of each of these vectors have norms of order one. The second derivative of the energy of $\psi_t$ is therefore at most of order $N$.

The second point is that a product state of largest energy depends on the couplings, and so does the change of basis that maps it to $\up$. As a consequence, the coefficients $A_{ij}$ in \eqref{e.intro.psi} are not independent Gaussian random variables, and it is not clear a priori that the first-order term in \eqref{e.intro.expansion} is of order $tN$. However, for a fixed product state, the law of the couplings is invariant under the change of basis, so this term is a sum of squares of $N(N-1)/2$ independent Gaussian random variables, and it is therefore of order $tN$ outside of an event whose probability is exponentially small in $N^2$. Meanwhile, a product state is described by a number of real parameters that is proportional to $N$, so the set of product states can be discretized using a number of points that is only exponentially large in $N$. A union bound then yields a lower bound that holds simultaneously for all product states. The invariance of the law of the couplings plays a key role in this argument; see Remark~\ref{r.scope} for a discussion of models in which it fails.

We now turn to Theorem~\ref{t.blocks}. Let $\psi$ be a state that is a product over a partition whose blocks have at most $k$ elements. If the sites $i$ and $j$ belong to different blocks, then the quantity $\la \psi, \si_i^a \si_j^b \psi \ra$ is the product of $\la \psi, \si_i^a \psi \ra$ and $\la \psi, \si_j^b \psi \ra$. The contribution of these pairs of sites to the energy of $\psi$ thus only depends on the vectors $x_i := (\la \psi, \si_i^a \psi \ra)_{a}$, and it is given by the corresponding terms on the right side of \eqref{e.intro.classical}. The vectors $x_i$ need not be unit vectors, but they belong to the unit ball of $\R^3$. Since the right side of \eqref{e.intro.classical}, with all pairs of sites included, is affine in each $x_i$, its maximum over the unit balls is achieved on the unit spheres; its value at the vectors $x_i$ is therefore at most $\lprod(H_N)$. The energy of $\psi$ thus exceeds $\lprod(H_N)$ by at most the contribution of the correlations between sites of the same block, that is, of the quantities $\la \psi, \si_i^a \si_j^b \psi \ra - x_i^a x_j^b$ with $i$ and $j$ in the same block. By the representation of the energy as a quadratic form mentioned above, the contribution of a block $S$ is bounded by a multiple of the cardinality of $S$ times the operator norm of the matrix of the couplings between the sites of $S$; and with high probability, all these operator norms, for sets $S$ with at most $k$ elements, are at most of order $\sqrt{(k/N) \log(eN/k)}$.

\subsection*{Organization and notation} Section~\ref{s.prelim} contains some notation and two estimates that are used for both theorems: a bound on the quadratic form that represents the energy, and a bound on the operator norms of the matrices of the couplings between the sites of a set. In Section~\ref{s.structure}, we state the two propositions corresponding to the two points in the outline of the proof of Theorem~\ref{t.main}, and we show that they imply this theorem, in the more precise form of Proposition~\ref{p.improve}; these two propositions are proved in Sections~\ref{s.rotation} and \ref{s.uniform} respectively. Theorem~\ref{t.blocks} and Corollary~\ref{c.depth} are proved in Section~\ref{s.blocks}, which can be read independently of Sections~\ref{s.structure} to~\ref{s.uniform}.

Throughout the paper, unless otherwise specified, the indices $i,j,\ell$ range over the set $\{1,\ldots,N\}$, and the indices $a,b$ range over the set $\{1,2,3\}$, including in summations. We denote by $|S|$ the cardinality of a finite set $S$, by $|x|$ the Euclidean norm of a vector $x$ of $\R^n$ or $\C^n$, by $x \cdot y$ the Euclidean inner product of two vectors $x,y$ of $\R^n$, and by~$\| \cdot \|$ the norm on $(\C^2)^{\otimes N}$ associated with the inner product $\la \cdot \, , \cdot \ra$; we use the same notation for the standard inner product on $\C^2$. For every matrix~$M$, we denote by $M^\tsp$ its transpose, by $M^*$ its conjugate transpose, by $\|M\|_{\op}$ its operator norm, that is, its largest singular value, and by $\|M\|_{\F}$ its Frobenius norm, that is, the square root of the sum of the squared moduli of its entries. We denote by $\Id$ the identity matrix, whose size should be clear from the context.

\medskip

\noindent \textbf{Statement on AI use.} The results of this paper were obtained with the assistance of GPT-6.3 Astra and Claude Fable 5.2. I have verified all statements and proofs myself and have revised the paper.

\medskip

\noindent \textbf{Acknowledgments.} I would like to warmly thank David Gamarnik for stimulating discussions. I acknowledge support from the MSCA grant SLOHD (101203974).

%
%
%
%
%
%

\section{Preliminaries}
\label{s.prelim}

In this section, we introduce some notation, and we record two elementary estimates that are used in the proofs of both Theorem~\ref{t.main} and Theorem~\ref{t.blocks}.

\subsection*{Pauli matrices} The matrices $\si^1, \si^2, \si^3$ are Hermitian, and for all $a,b$, we have
\begin{equation}
\label{e.pauli.trace}
\si^a \si^b + \si^b \si^a = 2 \, \1_{\{a = b\}} \, \Id, \qquad \Tr(\si^a) = 0, \qquad \Tr(\si^a \si^b) = 2 \, \1_{\{a = b\}}.
\end{equation}
Together with the identity matrix, they form a basis of the real vector space of Hermitian matrices of size $2$. By the first identity in \eqref{e.pauli.trace} with $a = b$, the square of each of these matrices is the identity matrix. The matrices $\si_i^a$ are therefore Hermitian and unitary, and the first identity in \eqref{e.pauli.trace} also holds with $\si_i^a$ and $\si_i^b$ in place of $\si^a$ and $\si^b$. The matrices $\si_i^a$ and $\si_j^b$ commute whenever $i \neq j$. For every $i$, we also write
\begin{equation*}  
X_i := \si_i^1, \qquad Y_i := \si_i^2, \qquad Z_i := \si_i^3,
\end{equation*}
and we have
\begin{equation}
\label{e.pauli}
Y_i X_i = - X_i Y_i = - \ii Z_i \quad \text{ and } \quad Z_i X_i = - X_i Z_i = \ii Y_i.
\end{equation}

\subsection*{Coupling matrices} We call \emph{coupling matrix} any real symmetric matrix $K$ of size~$3N$, with rows and columns indexed by the pairs $(i,a)$, whose entry in row $(i,a)$ and column $(j,b)$ we denote by~$K_{ij}^{ab}$, and such that $K_{ii}^{ab} = 0$ for all $i$, $a$ and $b$. For all $i$ and $j$, we denote by $K_{ij}$ the matrix of size $3$ with entries $(K_{ij}^{ab})_{a,b}$; we thus have $K_{ji} = K_{ij}^\tsp$ and $K_{ii} = 0$. With every coupling matrix $K$, we associate the Hermitian matrix
\begin{equation}
\label{e.def.HK}
H(K) := \frac 1 2 \sum_{i,j} \sum_{a,b} K_{ij}^{ab} \, \si_i^a \si_j^b = \sum_{i < j} \sum_{a,b} K_{ij}^{ab} \, \si_i^a \si_j^b,
\end{equation}
where the second equality follows from the identities $K_{ij}^{ab} = K_{ji}^{ba}$ and $K_{ii}^{ab} = 0$, and from the fact that $\si_i^a$ and $\si_j^b$ commute for $i \neq j$. We denote by $J$ the random coupling matrix such that
\begin{equation}
\label{e.def.J}
J_{ij}^{ab} := \sqrt{\frac{2}{N-1}} \, g_{ij}^{ab} \qquad \text{ for all } i < j \text{ and } a,b,
\end{equation}
so that $H_N = H(J)$. Finally, for every coupling matrix $K$ and every subset $S$ of $\{1,\ldots,N\}$, we denote by $K^S$ the coupling matrix with entries
\begin{equation}
\label{e.def.KS}
(K^S)_{ij}^{ab} := K_{ij}^{ab} \, \1_{\{i \in S\}} \, \1_{\{j \in S\}} .
\end{equation}
The matrix $H(K^S)$ thus only contains the interactions between the sites in $S$. If $S \subset S'$, then $K^S$ is obtained from $K^{S'}$ by multiplying it on both sides by a diagonal matrix whose entries belong to $\{0,1\}$, and therefore
\begin{equation}
\label{e.norm.KS}
\|K^S\|_{\op} \le \|K^{S'}\|_{\op} \le \|K\|_{\op}.
\end{equation}

\subsection*{The energy as a quadratic form} Let $K$ be a coupling matrix. Since the matrices~$\si_i^a$ are Hermitian, we have, for every state $\psi$,
\begin{equation}
\label{e.energy.quadratic}
\la \psi, H(K) \psi \ra = \frac 1 2 \sum_{i,j} \sum_{a,b} K_{ij}^{ab} \, \la \si_i^a \psi, \si_j^b \psi \ra.
\end{equation}
In other words, the quantity $\la \psi, H(K) \psi \ra$, which we call the energy of $\psi$ for $H(K)$, is a quadratic form, with matrix $K$, in the vectors~$\si_i^a \psi$. This motivates the following definitions. For any two families $v = (v_i^a)$ and $w = (w_i^a)$ of vectors of $(\C^2)^{\otimes N}$ indexed by the pairs $(i,a)$, we set
\begin{equation}
\label{e.def.Q}
Q_K(v,w) := \frac 1 2 \sum_{i,j} \sum_{a,b} K_{ij}^{ab} \, \la v_i^a, w_j^b \ra \quad \text{ and } \quad \|v\| := \Ll( \sum_{i} \sum_a \|v_i^a\|^2 \Rr)^{\frac 1 2}.
\end{equation}
The mapping $Q_K$ is sesquilinear, and since the matrix $K$ is real and symmetric, we have $Q_K(w,v) = \ov{Q_K(v,w)}$.

\begin{lemma}[bound on the quadratic form]
\label{l.quadratic}
For every coupling matrix $K$ and all families $v$ and $w$ of vectors of $(\C^2)^{\otimes N}$ indexed by the pairs $(i,a)$, we have
\begin{equation}
\label{e.bound.Q}
\Ll| Q_K(v,w) \Rr| \le \frac 1 2 \, \|K\|_{\op} \, \|v\| \, \|w\|.
\end{equation}
\end{lemma}

\begin{proof}
Let $(f_n)_{1 \le n \le 2^N}$ be an orthonormal basis of $(\C^2)^{\otimes N}$, and for every $n$, let $v^{(n)}$ and~$w^{(n)}$ be the vectors of $\C^{3N}$ with coordinates $(\la f_n, v_i^a \ra)_{i,a}$ and $(\la f_n, w_i^a \ra)_{i,a}$ respectively. Expanding the inner products in \eqref{e.def.Q} in the basis $(f_n)$, we see that $2 Q_K(v,w)$ is the sum over $n$ of the inner product in $\C^{3N}$ between $v^{(n)}$ and $K w^{(n)}$. By the Cauchy--Schwarz inequality,
\begin{equation*}  
2 \, |Q_K(v,w)| \le \|K\|_{\op} \sum_{n} |v^{(n)}| \, |w^{(n)}| \le \|K\|_{\op} \Ll( \sum_n |v^{(n)}|^2 \Rr)^{\frac 1 2} \Ll( \sum_n |w^{(n)}|^2 \Rr)^{\frac 1 2},
\end{equation*}
and \eqref{e.bound.Q} follows since the last two sums are $\|v\|^2$ and $\|w\|^2$.
\end{proof}

As a first application of Lemma~\ref{l.quadratic}, let $K$ be a coupling matrix, let $\psi$ be a state, and let $v$ be the family of vectors $v_i^a := \si_i^a \psi$. By \eqref{e.energy.quadratic}, we have $\la \psi, H(K) \psi \ra = Q_K(v,v)$, and since the matrices $\si_i^a$ are unitary, we have $\|v\|^2 = 3N$. The inequality \eqref{e.bound.Q} thus yields
\begin{equation}
\label{e.trivial.bound}
\Ll| \la \psi, H(K) \psi \ra \Rr| \le \frac{3 N}{2} \, \|K\|_{\op}.
\end{equation}

\subsection*{Operator norms} We next estimate the operator norms of the matrices $J^S$, uniformly over the sets $S$ of a given cardinality. For every $k \in \{1,\ldots,N\}$, we set
\begin{equation}
\label{e.def.Mk}
\mcl M_k := \max_{|S| = k} \, \|J^S\|_{\op},
\end{equation}
where the maximum is over all subsets $S$ of $\{1,\ldots,N\}$ with $k$ elements; in particular, $\mcl M_N = \|J\|_{\op}$. Only the case $k = N$ is used in the proof of Theorem~\ref{t.main}; the general case is used in the proof of Theorem~\ref{t.blocks}. The next lemma is a classical estimate, whose proof we include for completeness; we refer to \cite{vershynin2018high} for a thorough presentation of arguments of this type.

\begin{lemma}[operator norms]
\label{l.norm}
For all integers $N \ge 2$ and $k \in \{1,\ldots,N\}$, we have
\begin{equation}
\label{e.norm}
\P \Ll[ \mcl M_k \ge 24 \sqrt{\frac k N \log \Ll( \frac{eN}{k} \Rr)} \, \Rr] \le 2 \Ll( \frac{k}{eN} \Rr)^k.
\end{equation}
In particular,
\begin{equation}
\label{e.norm.J}
\P \Ll[ \|J\|_{\op} \ge 24 \Rr] \le 2 e^{-N}.
\end{equation}
\end{lemma}

\begin{proof}
We fix a subset $S$ of $\{1,\ldots,N\}$ with $k$ elements. We denote by $\mathbb S_S$ the set of vectors $u = (u_i^a) \in \R^{3N}$ such that $|u| = 1$ and $u_i^a = 0$ for all $i \notin S$ and all $a$; this is the unit sphere of a space of dimension $3k$. By the definition of $J^S$ in \eqref{e.def.KS} and the symmetry of $J$, we have, for every $u \in \mathbb S_S$,
\begin{equation*}  
u \cdot J^S u = u \cdot J u = 2 \sum_{i < j} \sum_{a,b} J_{ij}^{ab} \, u_i^a u_j^b.
\end{equation*}
By \eqref{e.def.J}, the random variables $J_{ij}^{ab}$ with $i < j$ are independent centered Gaussians with variance $2/(N-1)$. The quantity in the previous display is therefore a centered Gaussian random variable, and its variance is
\begin{equation*}  
\frac{8}{N-1} \sum_{i < j} \sum_{a,b} (u_i^a)^2 (u_j^b)^2 \le \frac{4}{N-1} \Ll( \sum_i \sum_a (u_i^a)^2 \Rr)^2 = \frac{4}{N-1}.
\end{equation*}
Hence, for every $u \in \mathbb S_S$ and $r \ge 0$,
\begin{equation}
\label{e.tail}
\P \Ll[ |u \cdot J u| \ge r \Rr] \le 2 \exp \Ll( - \frac{(N-1) r^2}{8} \Rr).
\end{equation}
We next discretize the sphere $\mathbb S_S$. If the points of a subset of $\mathbb S_S$ are at distance larger than $1/4$ from one another, then the open balls of radius $1/8$ centered at these points, in the space of dimension $3k$ spanned by~$\mathbb S_S$, are pairwise disjoint and contained in the ball of radius $9/8$ centered at the origin; comparing the volumes of these balls, we see that this subset has at most~$9^{3k}$ elements. We can therefore choose such a subset $\Lambda_S$ that is maximal for inclusion. By maximality, for every $u \in \mathbb S_S$, there exists $u' \in \Lambda_S$ such that $|u - u'| \le 1/4$, and since the matrix $J^S$ is symmetric,
\begin{equation*}  
\Ll| u \cdot J^S u - u' \cdot J^S u' \Rr| = \Ll| (u - u') \cdot J^S (u + u') \Rr| \le \frac 1 2 \, \|J^S\|_{\op}.
\end{equation*}
Since the entries $(J^S)_{ij}^{ab}$ vanish unless $i$ and $j$ belong to $S$, the operator norm of $J^S$ is the supremum of $|u \cdot J^S u|$ over $u \in \mathbb S_S$, and it follows that
\begin{equation*}  
\|J^S\|_{\op} \le 2 \max_{u' \in \Lambda_S} |u' \cdot J u'|.
\end{equation*}
Since $k! \ge (k/e)^k$, there are at most $(eN/k)^k$ subsets of $\{1,\ldots,N\}$ with $k$ elements. By a union bound over these subsets and over the elements of $\Lambda_S$, and by \eqref{e.tail}, we thus have, for every $r \ge 0$,
\begin{equation}
\label{e.union}
\P \Ll[ \mcl M_k \ge 2r \Rr] \le 2 \Ll( \frac{eN}{k} \Rr)^k \, 9^{3k} \exp \Ll( - \frac{(N-1) r^2}{8} \Rr).
\end{equation}
We now choose $r$ to be half of the threshold appearing in \eqref{e.norm}, that is,
\begin{equation*}  
r := 12 \sqrt{\frac k N \log \Ll( \frac{eN}{k} \Rr)}.
\end{equation*}
Since $2(N-1) \ge N$, we have
\begin{equation*}  
\frac{(N-1) r^2}{8} = \frac{18(N-1)}{N} \, k \log \Ll( \frac{eN}{k} \Rr) \ge 9 k \log \Ll( \frac{eN}{k} \Rr).
\end{equation*}
Since $3 \log 9 \le 7$ and $\log(eN/k) \ge 1$, we also have $9^{3k} \le e^{7k} \le (eN/k)^{7k}$. The right side of \eqref{e.union} is therefore at most $2 (eN/k)^{-k}$, and this is \eqref{e.norm}. Finally, we obtain \eqref{e.norm.J} by choosing $k = N$ in \eqref{e.norm}.
\end{proof}

By \eqref{e.trivial.bound} with $K = J$, we have $|\la \psi, H_N \psi \ra| \le 3N \|J\|_{\op}/2$ for every state $\psi$. In view of the definitions of $\lmax$ and $\lprod$ in \eqref{e.def.lambda}, the bound \eqref{e.norm.J} thus implies that
\begin{equation}
\label{e.order.N}
\P \Ll[ |\lmax(H_N)| \le 36 N \ \text{ and } \ |\lprod(H_N)| \le 36 N \Rr] \ge 1 - 2 e^{-N}.
\end{equation}

%
%
%
%
%
%

\section{Product states are not optimal: structure of the proof}
\label{s.structure}

In this section, we reduce the proof of Theorem~\ref{t.main} to two propositions: a deterministic lower bound on the energy of the states obtained by rotating one specific product state, and a probabilistic estimate on the couplings. We also state a more precise version of this theorem, Proposition~\ref{p.improve}, in which the states that improve on the product states are explicit.

\subsection*{Change of basis} We denote by $\up$ the product state $\omega_\uparrow \otimes \cdots \otimes \omega_\uparrow$ with $\omega_\uparrow := (1,0) \in \C^2$, in which all spins point up; it satisfies $Z_i \up = \up$ for every $i$. We denote by~$\Orth$ the set of orthogonal matrices of size $3$. For every $O = (O_1, \ldots, O_N) \in \Orth^N$, we denote the entries of the matrix $O_i$ by $(O_i^{ab})_{a,b}$, and we identify $O$ with the orthogonal matrix of size $3N$ with entries $O_{ij}^{ab} := \1_{\{i = j\}} \, O_i^{ab}$. For every coupling matrix $K$, the matrix $O^\tsp K O$ is then a coupling matrix, and
\begin{equation}
\label{e.rotated.K}
(O^\tsp K O)_{ij} = O_i^\tsp K_{ij} \, O_j \quad \text{ for all } i,j, \qquad \|O^\tsp K O\|_{\op} = \|K\|_{\op}.
\end{equation}
The next lemma states that every product state is the image of $\up$ under a change of basis that preserves the form of the Hamiltonian.

\begin{lemma}[change of basis]
\label{l.basis}
For every product state $\Omega$, there exist $O \in \Orth^N$ and unitary matrices $W_1, \ldots, W_N$ of size $2$ such that the matrix $W := W_1 \otimes \cdots \otimes W_N$ satisfies $W \up = \Omega$ and, for every coupling matrix~$K$,
\begin{equation}
\label{e.basis}
W^* H(K) \, W = H(O^\tsp K O).
\end{equation}
\end{lemma}

\begin{proof}
We write $\Omega = \omega_1 \otimes \cdots \otimes \omega_N$, where $\omega_1, \ldots, \omega_N$ are unit vectors of $\C^2$. For every~$i$, let $W_i$ be a unitary matrix of size $2$ whose first column is $\omega_i$, and let $W := W_1 \otimes \cdots \otimes W_N$. The matrix $W$ is unitary, and $W \up = \Omega$.

For all $i$ and~$a$, the matrix $W_i^* \si^a W_i$ is Hermitian and its trace vanishes. By the properties of the Pauli matrices recalled around \eqref{e.pauli.trace}, there exist real numbers $O_i^{ab}$ such that, for every $a$,
\begin{equation}
\label{e.conj.pauli}
W_i^* \si^a W_i = \sum_{b} O_i^{ab} \, \si^{b}.
\end{equation}
The matrix $O_i$ of size $3$ with entries $(O_i^{ab})_{a,b}$ is orthogonal: indeed, by \eqref{e.pauli.trace} and \eqref{e.conj.pauli}, the trace of the product of $W_i^* \si^a W_i$ and $W_i^* \si^b W_i$ is on the one hand equal to $2 \, \1_{\{a = b\}}$, and on the other hand equal to twice the entry of the matrix $O_i \, O_i^\tsp$ in row $a$ and column $b$. By \eqref{e.conj.pauli}, we also have $W^* \si_i^a W = \sum_{b} O_i^{ab} \, \si_i^{b}$ for all $i$ and $a$. Substituting this identity into the definition of $H(K)$ in \eqref{e.def.HK}, we obtain that, for every coupling matrix $K$, the matrix $W^* H(K) \, W$ is of the form $H(K')$, where $K'$ is the coupling matrix such that $K'_{ij} = O_i^\tsp K_{ij} \, O_j$ for all $i,j$. By \eqref{e.rotated.K}, this is \eqref{e.basis} with $O := (O_1, \ldots, O_N)$.
\end{proof}

\subsection*{Rotations} For every coupling matrix $K$, we denote by $A(K)$ the real matrix of size~$N$ with entries
\begin{equation}
\label{e.def.A}
A(K)_{ij} := \frac{K_{ij}^{12} + K_{ij}^{21}}{2} .
\end{equation}
Since $K_{ij}^{21} = K_{ji}^{12}$ and $K_{ii}^{12} = 0$, the matrix $A(K)$ is symmetric and its diagonal entries vanish. The mapping $K \mapsto A(K)$ is linear. Moreover, the matrix $A(K)$ is the symmetric part of the matrix $(K_{ij}^{12})_{i,j}$, which is a submatrix of $K$, and therefore
\begin{equation}
\label{e.norm.A}
\|A(K)\|_{\op} \le \|K\|_{\op}.
\end{equation}
The next proposition makes the expansion in \eqref{e.intro.expansion} precise. It is a deterministic statement: no assumption is made on the coupling matrix.

\begin{proposition}[rotating the state $\up$]
\label{p.gain}
Let $K$ be a coupling matrix, let $A := A(K)$, and for every $t \in \R$, let
\begin{equation}
\label{e.def.psi}
\psi_t := \exp \Ll( \frac{\ii t}{2} \sum_{i < j} A_{ij} \, X_i X_j \Rr) \up.
\end{equation}
For every $t \ge 0$, we have
\begin{equation}
\label{e.gain}
\la \psi_t, H(K) \psi_t \ra \ge \la \up, H(K) \up \ra + t \, \|A\|_{\F}^2 - 4 t^2 N \, \|K\|_{\op}^3.
\end{equation}
\end{proposition}

In view of Lemma~\ref{l.basis}, we will apply Proposition~\ref{p.gain} to coupling matrices of the form~$O^\tsp J O$, where $O \in \Orth^N$ is associated with a product state that may itself depend on $J$. The next proposition provides the estimates that we need on these matrices, uniformly over $O \in \Orth^N$. In particular, the fact that Lemma~\ref{l.basis} does not determine $O$ uniquely plays no role.

\begin{proposition}[uniform lower bound]
\label{p.couplings}
There exists a constant $C < +\infty$ such that, for every integer $N \ge 2$, the following holds with probability at least $1 - C e^{-N}$: we have $\|J\|_{\op} \le 24$ and, for every $O \in \Orth^N$,
\begin{equation}
\label{e.couplings}
\|A(O^\tsp J O)\|_{\F}^2 \ge \frac N 4.
\end{equation}
\end{proposition}

Propositions~\ref{p.gain} and \ref{p.couplings} are proved in Sections~\ref{s.rotation} and \ref{s.uniform} respectively. We now show that they imply the following more precise version of our first main result, in which the states that improve on the product states are explicit.

\begin{proposition}[improving every product state]
\label{p.improve}
Let
\begin{equation}
\label{e.def.c}
t := \frac{1}{32 \cdot 24^3} \quad \text{ and } \quad c := \frac{1}{256 \cdot 24^3}.
\end{equation}
There exists a constant $C < +\infty$ such that, for every integer $N \ge 2$, the following holds with probability at least $1 - C e^{-N}$: for every product state $\Omega$, there exist a real symmetric matrix $A$ of size $N$ with $\|A\|_{\op} \le 24$, and matrices $\tau_1, \ldots, \tau_N$ of size $2^N$, where each $\tau_i$ acts as a Hermitian and unitary matrix of size $2$ on the $i$-th factor of $(\C^2)^{\otimes N}$ and as the identity on the other factors, such that the state
\begin{equation}
\label{e.def.improved}
\psi := \exp \Ll( \frac{\ii t}{2} \sum_{i < j} A_{ij} \, \tau_i \tau_j \Rr) \Omega
\end{equation}
satisfies
\begin{equation}
\label{e.improve}
\la \psi, H_N \psi \ra \ge \la \Omega, H_N \Omega \ra + cN.
\end{equation}
\end{proposition}

The matrices $\tau_i \tau_j$ in \eqref{e.def.improved} commute with one another. The state $\psi$ is therefore obtained from the product state~$\Omega$ by applying successively, for each pair of sites $i < j$, the unitary matrix $\exp(\ii t A_{ij} \, \tau_i \tau_j/2)$, which only acts on the sites $i$ and $j$. The product state~$\Omega$ is itself obtained from $\up$ by applying a unitary matrix of size $2$ at each site.

\begin{proof}[Proof of Proposition~\ref{p.improve}]
Let $C$ be the constant given by Proposition~\ref{p.couplings}. We fix an integer $N \ge 2$ and a realization of the couplings such that the event described in Proposition~\ref{p.couplings} holds. Let $\Omega$ be a product state, let $O \in \Orth^N$ and $W = W_1 \otimes \cdots \otimes W_N$ be given by Lemma~\ref{l.basis}, let $K := O^\tsp J O$, let $A := A(K)$, and let $\psi_t$ be the state defined in \eqref{e.def.psi}, for this choice of $K$ and for $t$ as in \eqref{e.def.c}. We set $\psi := W \psi_t$, which is a state since the matrix $W$ is unitary. Since $H_N = H(J)$ and $W \up = \Omega$, the identity \eqref{e.basis} yields
\begin{align*}  
\la \psi, H_N \psi \ra & = \la \psi_t, W^* H(J) \, W \, \psi_t \ra = \la \psi_t, H(K) \psi_t \ra,
\\
\la \Omega, H_N \Omega \ra & = \la \up, W^* H(J) \, W \up \ra = \la \up, H(K) \up \ra.
\end{align*}
Moreover, by \eqref{e.rotated.K} and our choice of the realization of the couplings, we have $\|K\|_{\op} = \|J\|_{\op} \le 24$, and therefore $\|A\|_{\op} \le 24$ by \eqref{e.norm.A}, as well as $\|A\|_{\F}^2 \ge N/4$. Proposition~\ref{p.gain} thus gives
\begin{equation*}  
\la \psi, H_N \psi \ra \ge \la \Omega, H_N \Omega \ra + \frac{t N}{4} - 4 \cdot 24^3 \, t^2 N = \la \Omega, H_N \Omega \ra + cN,
\end{equation*}
which is \eqref{e.improve}; the value of $t$ in \eqref{e.def.c} is the one that maximizes the quantity $t/4 - 4 \cdot 24^3 \, t^2$.

It remains to verify that the state $\psi$ is of the form \eqref{e.def.improved}. For every $i$, let $\tau_i := W X_i W^*$. Since $W = W_1 \otimes \cdots \otimes W_N$, the matrix $\tau_i$ acts as $W_i \si^1 W_i^*$ on the $i$-th factor of $(\C^2)^{\otimes N}$, and as the identity on the other factors; and the matrix $W_i \si^1 W_i^*$ is Hermitian and unitary. Since $W$ is unitary, we have $W X_i X_j W^* = \tau_i \tau_j$ for all $i < j$, and $W^* \Omega = \up$. By the definition of $\psi_t$ in \eqref{e.def.psi}, we thus have
\begin{equation*}  
\psi = W \psi_t = \exp \Ll( \frac{\ii t}{2} \sum_{i < j} A_{ij} \, \tau_i \tau_j \Rr) \Omega,
\end{equation*}
as announced.
\end{proof}

\begin{proof}[Proof of Theorem~\ref{t.main}]
Let $c$ be as in \eqref{e.def.c}, and let $C$ be the constant given by Proposition~\ref{p.improve}. We fix an integer $N \ge 2$ and a realization of the couplings such that the event described in Proposition~\ref{p.improve} holds, and we recall the definitions of $\lmax$ and $\lprod$ in \eqref{e.def.lambda}. The set of product states is compact, so there exists a product state $\Omega$ such that $\la \Omega, H_N \Omega \ra = \lprod(H_N)$. For this product state, there exists a state $\psi$ such that \eqref{e.improve} holds, and therefore $\lmax(H_N) \ge \lprod(H_N) + cN$. We have thus shown that the event appearing in \eqref{e.main} contains the event described in Proposition~\ref{p.improve}, and this proves \eqref{e.main}.
\end{proof}

\begin{remark}[on the invariance of the law of the couplings]
\label{r.scope}
The fact that the nine couplings attached to each pair of sites are independent centered Gaussian random variables with the same variance is used in the proof of Proposition~\ref{p.couplings} to ensure that, for each fixed $O \in \Orth^N$, the matrix $O^\tsp J O$ has the same law as $J$; see Lemma~\ref{l.fixed}. This is the reason why the lower bound in \eqref{e.couplings} holds for every $O \in \Orth^N$, and thus why every product state can be improved. The situation is different for models with fewer couplings. Consider for instance a coupling matrix $K$ such that, for all $i$ and $j$, the matrix $K_{ij}$ is a multiple of the identity matrix, as is the case for the Heisenberg spin glass studied in \cite{bray1980replica, kavokine2024exact}. We then have $A(K) = 0$, and $O^\tsp K O = K$ whenever $O_1 = \cdots = O_N$. For such choices of $O$, the first-order term in \eqref{e.gain}, with $O^\tsp K O$ in place of $K$, therefore vanishes. This is consistent with the fact that, in this case, the product states of the form $\omega \otimes \cdots \otimes \omega$, which correspond to such choices of $O$ in Lemma~\ref{l.basis}, are eigenvectors of $H(K)$. For such models, the conclusion of Proposition~\ref{p.couplings} is therefore false, and our proof of Theorem~\ref{t.main} does not apply as it stands.
\end{remark}

%
%
%
%
%
%

\section{The energy of the rotated states}
\label{s.rotation}

The goal of this section is to prove Proposition~\ref{p.gain}. Throughout the section, we fix a coupling matrix $K$, we let $A := A(K)$ and $\psi_t$ be as in the statement of this proposition, and for every $t \in \R$, we set
\begin{equation}
\label{e.def.U}
U(t) := \exp \Ll( \frac{\ii t}{2} \sum_{i < j} A_{ij} \, X_i X_j \Rr) \quad \text{ and } \quad E(t) := \la \psi_t, H(K) \psi_t \ra,
\end{equation}
so that $\psi_t = U(t) \up$. We proceed in three steps. We first compute the effect of the conjugation by $U(t)$ on the Pauli matrices at each site. We then use the representation of the energy $E(t)$ as a quadratic form in certain vectors, and we estimate the derivatives of these vectors. Finally, we compute the first derivative of $E$ at $t = 0$, and we bound its second derivative.

We start with an observation and some notation. The matrix $X_i$ flips the spin at site $i$, in the sense that it exchanges the two elements of the canonical basis of the $i$-th factor of $(\C^2)^{\otimes N}$. The vectors $\up$, $X_j \up$ and $X_j X_\ell \up$ with $j < \ell$ are therefore distinct elements of the canonical basis of $(\C^2)^{\otimes N}$, and in particular,
\begin{equation}
\label{e.orthonormal}
\text{the family } \ \big\{ \up \big\} \cup \big\{ X_j \up \big\}_{j} \cup \big\{ X_j X_\ell \up \big\}_{j < \ell} \ \text{ is orthonormal.}
\end{equation}
For every $i$, we set
\begin{equation}
\label{e.def.D}
D_i := \sum_{j} A_{ij} X_j \quad \text{ and } \quad d_i := \sum_j A_{ij}^2.
\end{equation}
The matrix $D_i$ is Hermitian, and since the matrices $X_1, \ldots, X_N$ commute with one another, it commutes with each of them. Since $A_{ii} = 0$, the matrix $D_i$ only involves sites different from~$i$, and thus it also commutes with $Y_i$ and $Z_i$.

\subsection*{The rotated Pauli matrices} The fact that the matrices $X_1, \ldots, X_N$ commute with one another allows us to compute explicitly the effect of the conjugation by $U(t)$ on the Pauli matrices at each site.

\begin{lemma}[rotated Pauli matrices]
\label{l.heisenberg}
For every $i$ and $t \in \R$, we have $U(t)^* X_i \, U(t) = X_i$, and for every $a \in \{2,3\}$,
\begin{equation}
\label{e.heisenberg}
U(t)^* \si_i^a \, U(t) = \si_i^a \, e^{\ii t X_i D_i}.
\end{equation}
\end{lemma}

\begin{proof}
We fix $i$ and $t \in \R$. By \eqref{e.def.U}, we have $U(t) = \exp(\ii t G)$, where
\begin{equation*}  
G := \frac 1 2 \sum_{j < \ell} A_{j\ell} X_j X_\ell.
\end{equation*}
The matrix $G$ is a polynomial in $X_1, \ldots, X_N$, so the matrix $U(t)$ commutes with $X_i$, and thus $U(t)^* X_i \, U(t) = X_i$. Collecting the terms of $G$ that involve the site $i$, and using that the matrix $A$ is symmetric, we can write
\begin{equation*}  
G = \frac 1 2 X_i D_i + \td G, \qquad \text{ where } \quad \td G := \frac 1 2 \sum_{\substack{j < \ell \\ j,\ell \neq i}} A_{j\ell} X_j X_\ell.
\end{equation*}
The matrices $X_i D_i$ and $\td G$ commute, so $U(t) = \exp(\ii t \td G) \exp(\ii t X_i D_i/2)$. Let $a \in \{2,3\}$, so that $\si_i^a$ is one of the matrices $Y_i$ and $Z_i$. Since $\td G$ only involves sites different from $i$, it commutes with $\si_i^a$, and thus
\begin{equation}
\label{e.conj.R}
U(t)^* \si_i^a \, U(t) = e^{-\ii t X_i D_i/2} \, \si_i^a \, e^{\ii t X_i D_i/2}.
\end{equation}
By \eqref{e.pauli}, the matrix $\si_i^a$ anticommutes with $X_i$, and we have seen that it commutes with~$D_i$. Hence $(X_i D_i)^n \si_i^a = \si_i^a \, (- X_i D_i)^n$ for every integer $n \ge 0$, and therefore
\begin{equation*}  
e^{-\ii t X_i D_i/2} \, \si_i^a = \si_i^a \, e^{\ii t X_i D_i/2}.
\end{equation*}
Combining this with \eqref{e.conj.R} yields \eqref{e.heisenberg}.
\end{proof}

\subsection*{The energy as a quadratic form} For all $i$, $a$ and $t \in \R$, we set
\begin{equation}
\label{e.def.v}
v_i^a(t) := U(t)^* \si_i^a \, U(t) \up,
\end{equation}
and we write $v(t) := (v_i^a(t))$. Since the matrix $U(t)$ is unitary and $\psi_t = U(t) \up$, we have $\la \si_i^a \psi_t, \si_j^b \psi_t \ra = \la v_i^a(t), v_j^b(t) \ra$ for all $i,j$ and $a,b$. By \eqref{e.energy.quadratic} and the definition of $Q_K$ in \eqref{e.def.Q}, we thus have
\begin{equation}
\label{e.E.quadratic}
E(t) = Q_K \big( v(t), v(t) \big).
\end{equation}
We denote derivatives with respect to $t$ by dots; in particular, $\dot v(t)$ and $\ddot v(t)$ are the first and second derivatives of the mapping $t \mapsto v(t)$, which is smooth. Since $Q_K$ is sesquilinear and $Q_K(w,v) = \ov{Q_K(v,w)}$, we deduce from~\eqref{e.E.quadratic} that
\begin{equation}
\label{e.derivatives.E}
\begin{aligned}
\dot E(t) & = 2 \re Q_K \big(v(t), \dot v(t)\big),
\\
\ddot E(t) & = 2 \, Q_K \big(\dot v(t), \dot v(t)\big) + 2 \re Q_K \big( v(t), \ddot v(t) \big).
\end{aligned}
\end{equation}
In view of Lemma~\ref{l.quadratic}, we can therefore bound the second derivative of $E$ in terms of the operator norm of $K$ and of the norms of $v(t)$ and of its first two derivatives. The point of this representation is that each of the vectors $\dot v_i^a(t)$ and $\ddot v_i^a(t)$ has a norm of order one, as the next lemma shows. This would not be apparent from estimates based on operator norms: for instance, the operator norm of $D_i$ is the sum over $j$ of $|A_{ij}|$, which for the coupling matrices of interest is of order $\sqrt N$, whereas the norm of the vector $D_i \up$ is the square root of the sum over $j$ of $A_{ij}^2$, which is of order one.

\begin{lemma}[derivatives of $v$]
\label{l.derivatives}
For every $i$ and $t \in \R$, we have $\dot v_i^1(t) = 0$, and for every $a \in \{2,3\}$,
\begin{equation}
\label{e.derivatives.v}
\dot v_i^a(t) = \ii \, \si_i^a \, e^{\ii t X_i D_i} \, X_i D_i \up \quad \text{ and } \quad \ddot v_i^a(t) = - \si_i^a \, e^{\ii t X_i D_i} \, D_i^2 \up .
\end{equation}
Moreover, for every $t \in \R$,
\begin{equation}
\label{e.norms.v}
\|v(t)\|^2 = 3N, \qquad \|\dot v(t)\|^2 = 2 \sum_i d_i, \qquad \|\ddot v(t)\|^2 \le 6 \sum_i d_i^2.
\end{equation}
\end{lemma}

\begin{proof}
By Lemma~\ref{l.heisenberg} and the definition of $v_i^a(t)$ in \eqref{e.def.v}, we have $v_i^1(t) = X_i \up$, and for every $a \in \{2,3\}$,
\begin{equation*}  
v_i^a(t) = \si_i^a \, e^{\ii t X_i D_i} \up.
\end{equation*}
Differentiating these identities, and using that $(X_i D_i)^2 = D_i^2$ since $X_i$ and $D_i$ commute and $X_i^2 = \Id$, we obtain that $\dot v_i^1(t) = 0$ and that \eqref{e.derivatives.v} holds.

Each vector $v_i^a(t)$ is the image of the unit vector $\up$ under a unitary matrix, so it is a unit vector, and $\|v(t)\|^2 = 3N$. The matrices $\si_i^a$, $e^{\ii t X_i D_i}$ and $X_i$ are also unitary, so we deduce from~\eqref{e.derivatives.v} that for every $a \in \{2,3\}$,
\begin{equation}
\label{e.norms.vi}
\|\dot v_i^a(t)\| = \|D_i \up\| \quad \text{ and } \quad \|\ddot v_i^a(t)\| = \|D_i^2 \up\|.
\end{equation}
By the definition of $D_i$ in \eqref{e.def.D}, and since the matrices $X_j$ commute with one another and square to the identity, we have
\begin{equation*}  
D_i \up = \sum_j A_{ij} \, X_j \up \quad \text{ and } \quad D_i^2 \up = d_i \up + 2 \sum_{j < \ell} A_{ij} A_{i\ell} \, X_j X_\ell \up.
\end{equation*}
The orthonormality property in \eqref{e.orthonormal} thus yields
\begin{equation*}  
\|D_i \up\|^2 = d_i \quad \text{ and } \quad \|D_i^2 \up\|^2 = d_i^2 + 4 \sum_{j < \ell} A_{ij}^2 A_{i\ell}^2 \le 3 d_i^2.
\end{equation*}
Combining this with \eqref{e.norms.vi}, and summing over $i$ and over $a \in \{2,3\}$, we obtain the last two statements in \eqref{e.norms.v}.
\end{proof}

\subsection*{Conclusion} We can now complete the proof of Proposition~\ref{p.gain}.

\begin{proof}[Proof of Proposition~\ref{p.gain}]
We show that
\begin{equation}
\label{e.slope}
\dot E(0) = \|A\|_{\F}^2,
\end{equation}
and that, for every $t \in \R$,
\begin{equation}
\label{e.curvature}
|\ddot E(t)| \le 8 N \, \|K\|_{\op}^3.
\end{equation}
These two properties imply the proposition, since by Taylor's formula, for every $t \ge 0$,
\begin{equation*}  
E(t) \ge E(0) + t \dot E(0) - \frac{t^2}{2} \, \sup_{s \in [0,t]} |\ddot E(s)|,
\end{equation*}
and this is \eqref{e.gain}.

We start with the proof of \eqref{e.slope}. By \eqref{e.pauli}, we have $Y_i = \ii X_i Z_i$, and since $Z_i \up = \up$, we obtain that
\begin{equation}
\label{e.v.zero}
v_i^1(0) = X_i \up, \qquad v_i^2(0) = Y_i \up = \ii \, X_i \up, \qquad v_i^3(0) = Z_i \up = \up.
\end{equation}
By Lemma~\ref{l.derivatives} with $t = 0$, we have $\dot v_j^1(0) = 0$ for every $j$. Using also \eqref{e.pauli}, the fact that $D_j$ commutes with $Y_j$ and $Z_j$, and the identity $Y_j \up = \ii \, X_j \up$ from \eqref{e.v.zero}, we obtain that
\begin{align*}  
\dot v_j^2(0) & = \ii \, Y_j X_j D_j \up = Z_j D_j \up = D_j Z_j \up = \sum_\ell A_{j\ell} \, X_\ell \up, \\
\dot v_j^3(0) & = \ii \, Z_j X_j D_j \up = - Y_j D_j \up = - D_j Y_j \up = - \ii \sum_\ell A_{j\ell} \, X_j X_\ell \up.
\end{align*}
We now fix $i \neq j$ and use the orthonormality property in \eqref{e.orthonormal}. Since $A_{jj} = 0$, the vector $\dot v_j^3(0)$ is a linear combination of the vectors $X_j X_\ell \up$ with $\ell \neq j$, and each of these vectors is orthogonal to the three vectors in \eqref{e.v.zero}. Hence $\la v_i^a(0), \dot v_j^3(0) \ra = 0$ for every $a$. Similarly, using also that $A_{ji} = A_{ij}$, we find that
\begin{equation*}  
\la v_i^1(0), \dot v_j^2(0) \ra = A_{ij}, \qquad \la v_i^2(0), \dot v_j^2(0) \ra = - \ii A_{ij}, \qquad \la v_i^3(0), \dot v_j^2(0) \ra = 0.
\end{equation*}
Recalling that $K_{ii}^{ab} = 0$, we deduce from these identities and the definition of $Q_K$ in~\eqref{e.def.Q} that
\begin{equation*}  
2 \, Q_K \big( v(0), \dot v(0) \big) = \sum_{i,j} \Ll( K_{ij}^{12} - \ii K_{ij}^{22} \Rr) A_{ij}.
\end{equation*}
By \eqref{e.derivatives.E}, the symmetry of the matrix $A$, the identity $K_{ji}^{12} = K_{ij}^{21}$ and the definition of~$A$ in~\eqref{e.def.A}, we conclude that
\begin{equation*}  
\dot E(0) = \sum_{i,j} K_{ij}^{12} A_{ij} = \sum_{i,j} \frac{K_{ij}^{12} + K_{ji}^{12}}{2} \, A_{ij} = \sum_{i,j} A_{ij}^2 = \|A\|_{\F}^2.
\end{equation*}

We now turn to the proof of \eqref{e.curvature}. By \eqref{e.derivatives.E} and \eqref{e.bound.Q}, we have, for every $t \in \R$,
\begin{equation*}  
|\ddot E(t)| \le \|K\|_{\op} \Ll( \|\dot v(t)\|^2 + \|v(t)\| \, \|\ddot v(t)\| \Rr).
\end{equation*}
For every $i$, the quantity $d_i$ is the squared Euclidean norm of the $i$-th row of the matrix $A$, and therefore, by \eqref{e.norm.A},
\begin{equation*}  
d_i \le \|A\|_{\op}^2 \le \|K\|_{\op}^2.
\end{equation*}
The estimates in \eqref{e.norms.v} thus imply that $\|\dot v(t)\|^2 \le 2N \|K\|_{\op}^2$ and $\|\ddot v(t)\|^2 \le 6N \|K\|_{\op}^4$, and we obtain that
\begin{equation*}  
|\ddot E(t)| \le \|K\|_{\op} \Ll( 2 N \|K\|_{\op}^2 + \sqrt{3N} \, \sqrt{6N} \, \|K\|_{\op}^2 \Rr) = \big(2 + 3 \sqrt 2\big) N \, \|K\|_{\op}^3 .
\end{equation*}
Since $2 + 3 \sqrt 2 \le 8$, this proves \eqref{e.curvature}.
\end{proof}

\begin{remark}[choice of the rotations]
\label{r.choice}
The computation leading to \eqref{e.slope} does not use the specific form of the matrix $A$. If we replace $A(K)$ in the statement of Proposition~\ref{p.gain} by an arbitrary real symmetric matrix $B$ of size $N$ whose diagonal entries vanish, then this computation shows that
\begin{equation*}  
\dot E(0) = \sum_{i,j} K_{ij}^{12} B_{ij} = \sum_{i,j} A(K)_{ij} \, B_{ij}.
\end{equation*}
Among all such matrices $B$ with a prescribed Frobenius norm, the derivative $\dot E(0)$ is therefore maximal when $B$ is a positive multiple of $A(K)$. This explains the choice of the matrix $A(K)$ in Proposition~\ref{p.gain}.
\end{remark}

%
%
%
%
%
%

\section{A uniform lower bound on the first-order term}
\label{s.uniform}

The goal of this section is to prove Proposition~\ref{p.couplings}. We recall that $J$ is the random coupling matrix defined in \eqref{e.def.J}. We start by considering the quantity appearing in~\eqref{e.couplings} for one fixed choice of $O \in \Orth^N$.

\begin{lemma}[lower bound for a fixed change of basis]
\label{l.fixed}
For every integer $N \ge 2$ and every $O \in \Orth^N$, the matrices $O^\tsp J O$ and $J$ have the same law, and
\begin{equation}
\label{e.fixed}
\P \Ll[ \|A(O^\tsp J O)\|_{\F}^2 \le \frac N 2 \Rr] \le \Ll( \frac e 4 \Rr)^{\frac{N(N-1)}{8}}.
\end{equation}
\end{lemma}

\begin{proof}
For every $i < j$, the entries of the matrix $J_{ij}$ are independent centered Gaussian random variables with the same variance. The law of this matrix is therefore invariant under the mapping $M \mapsto O_i^\tsp M O_j$, which is a linear isometry of the space of real matrices of size $3$ equipped with the Frobenius norm. Since the matrices $(J_{ij})_{i < j}$ are independent, and since they determine the matrix $J$, we deduce from \eqref{e.rotated.K} that the matrices $O^\tsp J O$ and $J$ have the same law. It thus suffices to prove \eqref{e.fixed} with $O^\tsp J O$ replaced by $J$.

By the definitions of $A$ and $J$ in \eqref{e.def.A} and \eqref{e.def.J}, the random variables $(A(J)_{ij})_{i < j}$ are independent centered Gaussians with variance $1/(N-1)$. Writing $m := N(N-1)/2$ for the number of pairs $i < j$, and since the matrix $A(J)$ is symmetric with vanishing diagonal entries, we thus have
\begin{equation*}  
\|A(J)\|_{\F}^2 = 2 \sum_{i < j} A(J)_{ij}^2 = \frac{2}{N-1} \sum_{n = 1}^m \ga_n^2,
\end{equation*}
where $\ga_1, \ldots, \ga_m$ are independent standard Gaussian random variables. Since the expectation of $\exp(-\ga_1^2/2)$ is $2^{-1/2}$, Markov's inequality yields
\begin{equation*}  
\P \Ll[ \sum_{n = 1}^m \ga_n^2 \le \frac m 2 \Rr] \le e^{\frac m 4} \, \E \Ll[ \exp \Ll( - \frac 1 2 \sum_{n = 1}^m \ga_n^2 \Rr) \Rr] = e^{\frac m 4} \, 2^{-\frac m 2} = \Ll( \frac e 4 \Rr)^{\frac m 4}.
\end{equation*}
This is \eqref{e.fixed}, since the event on the left side is the event that $\|A(J)\|_{\F}^2 \le N/2$.
\end{proof}

The bound in \eqref{e.fixed} is exponentially small in $N^2$, while the set $\Orth^N$ has a dimension proportional to $N$, and can therefore be discretized using a number of points that is only exponentially large in $N$. This allows us to obtain a lower bound that holds uniformly over $\Orth^N$.

\begin{proof}[Proof of Proposition~\ref{p.couplings}]
We first record how the quantity $\|A(O^\tsp J O)\|_{\F}$ depends on $O$. For all $O, \td O \in \Orth^N$, we have
\begin{equation*}  
O^\tsp J O - \td O^\tsp J \td O = (O - \td O)^\tsp J O + \td O^\tsp J (O - \td O),
\end{equation*}
and the operator norm of the matrix $O - \td O$ is the largest of the operator norms of the matrices $O_i - \td O_i$. Hence
\begin{equation*}  
\|O^\tsp J O - \td O^\tsp J \td O\|_{\op} \le 2 \, \|J\|_{\op} \max_i \|O_i - \td O_i\|_{\op}.
\end{equation*}
Since the mapping $K \mapsto A(K)$ is linear, and since the Frobenius norm of a matrix of size $N$ is at most $\sqrt N$ times its operator norm, we deduce from \eqref{e.norm.A} that
\begin{equation}
\label{e.lipschitz}
\Ll| \|A(O^\tsp J O)\|_{\F} - \|A(\td O^\tsp J \td O)\|_{\F} \Rr| \le 2 \sqrt N \, \|J\|_{\op} \max_i \|O_i - \td O_i\|_{\op}.
\end{equation}

Since the set $\Orth$ is compact, there exists a finite set $\Theta \subset \Orth$ such that every element of $\Orth$ is at distance at most $1/240$ from an element of $\Theta$, for the distance induced by the operator norm. We denote by $\mcl G_N$ the event that
\begin{equation*}  
\|J\|_{\op} \le 24 \quad \text{ and } \quad \|A(\td O^\tsp J \td O)\|_{\F}^2 \ge \frac N 2 \ \text{ for every } \td O \in \Theta^N.
\end{equation*}
On this event, for every $O \in \Orth^N$, we can choose $\td O \in \Theta^N$ such that $\|O_i - \td O_i\|_{\op} \le 1/240$ for every $i$, and \eqref{e.lipschitz} then gives
\begin{equation*}  
\|A(O^\tsp J O)\|_{\F} \ge \sqrt{\frac N 2} - \frac{\sqrt N}{5} \ge \frac{\sqrt N}{2}.
\end{equation*}
In other words, on the event $\mcl G_N$, we have $\|J\|_{\op} \le 24$, and \eqref{e.couplings} holds for every $O \in \Orth^N$.

It remains to estimate the probability of $\mcl G_N$. The set $\Theta^N$ has $|\Theta|^N$ elements. By a union bound, the estimate \eqref{e.norm.J} from Lemma~\ref{l.norm}, and Lemma~\ref{l.fixed}, the probability that $\mcl G_N$ does not hold is at most
\begin{equation*}  
2 e^{-N} + |\Theta|^N \Ll( \frac e 4 \Rr)^{\frac{N(N-1)}{8}}.
\end{equation*}
Since $e/4 < 1$ and $|\Theta|$ does not depend on $N$, the second term is smaller than $e^{-N}$ for every sufficiently large $N$. Hence there exists a constant $C < +\infty$ such that, for every integer $N \ge 2$, the event $\mcl G_N$ has probability at least $1 - C e^{-N}$. This completes the proof.
\end{proof}

%
%
%
%
%
%

\section{Products of entangled blocks}
\label{s.blocks}

The goal of this section is to prove Theorem~\ref{t.blocks} and Corollary~\ref{c.depth}. We start with a variant of the classical representation \eqref{e.intro.classical} of the energy of product states, in which the spins are allowed to take values in the closed unit ball of $\R^3$ rather than in the unit sphere. For every coupling matrix $K$ and every $x = (x_1, \ldots, x_N) \in (\R^3)^N$, which we also regard as the vector of $\R^{3N}$ with coordinates $(x_i^a)$, we have
\begin{equation}
\label{e.xKx}
x \cdot K x = \sum_{i,j} x_i \cdot K_{ij} \, x_j.
\end{equation}

\begin{lemma}[product states and classical spins]
\label{l.classical}
Let $K$ be a coupling matrix, and let $x = (x_1, \ldots, x_N) \in (\R^3)^N$ be such that $|x_i| \le 1$ for every $i$. We have
\begin{equation}
\label{e.classical}
\frac 1 2 \, x \cdot K x \le \lprod(H(K)).
\end{equation}
\end{lemma}

\begin{proof}
We proceed in three steps.

\smallskip

\noindent \emph{Step 1.} We show that there exists $y = (y_1, \ldots, y_N) \in (\R^3)^N$ such that
\begin{equation}
\label{e.extreme}
x \cdot K x \le y \cdot K y \quad \text{ and } \quad |y_i| = 1 \ \text{ for every } i.
\end{equation}
Since $K_{ii} = 0$ and $K_{ji} = K_{ij}^\tsp$, we have, for every $i$,
\begin{equation*}  
x \cdot K x = 2 \, x_i \cdot h_i + \sum_{j, \ell \neq i} x_j \cdot K_{j\ell} \, x_\ell, \qquad \text{ where } \quad h_i := \sum_{j} K_{ij} \, x_j.
\end{equation*}
Neither the vector $h_i$ nor the last sum depends on $x_i$. If $|x_i| < 1$, we can therefore replace $x_i$ by a unit vector without decreasing the value of $x \cdot K x$: it suffices to choose $h_i/|h_i|$ if $h_i \neq 0$, and any unit vector otherwise. Doing this successively for each $i$, we obtain~\eqref{e.extreme}.

\smallskip

\noindent \emph{Step 2.} We show that, for every $i$, there exists a unit vector $\omega_i \in \C^2$ such that
\begin{equation}
\label{e.bloch}
\la \omega_i, \si^a \omega_i \ra = y_i^a \quad \text{ for every } a.
\end{equation}
Let $M_i$ be the sum over $a$ of $y_i^a \, \si^a$. This matrix is Hermitian, its trace vanishes, and by \eqref{e.pauli.trace} and since $|y_i| = 1$, its square is the identity matrix. The matrix $(\Id + M_i)/2$ is thus Hermitian, equal to its square, and of trace one: it is the orthogonal projection onto the line spanned by some unit vector $\omega_i \in \C^2$. For every $a$, the quantity $\la \omega_i, \si^a \omega_i \ra$ is therefore the trace of the product of $\si^a$ and $(\Id + M_i)/2$, and by \eqref{e.pauli.trace}, this trace is $y_i^a$.

\smallskip

\noindent \emph{Step 3.} We conclude. Let $\Omega := \omega_1 \otimes \cdots \otimes \omega_N$. For all $i \neq j$ and all $a,b$, the quantity $\la \Omega, \si_i^a \si_j^b \, \Omega \ra$ is the product of $\la \omega_i, \si^a \omega_i \ra$ and $\la \omega_j, \si^b \omega_j \ra$. Since $K_{ii} = 0$, we deduce from \eqref{e.bloch}, \eqref{e.def.HK} and \eqref{e.xKx} that
\begin{equation*}  
\la \Omega, H(K) \, \Omega \ra = \frac 1 2 \sum_{i,j} \sum_{a,b} K_{ij}^{ab} \, y_i^a y_j^b = \frac 1 2 \, y \cdot K y.
\end{equation*}
Since $\Omega$ is a product state, the left side is at most $\lprod(H(K))$, and by \eqref{e.extreme}, the right side is at least $x \cdot K x/2$. This proves \eqref{e.classical}.
\end{proof}

We can now state and prove the deterministic estimate behind Theorem~\ref{t.blocks}. We recall that the coupling matrix $K^S$ is defined in \eqref{e.def.KS}.

\begin{proposition}[energy of a product over a partition]
\label{p.blocks}
Let $K$ be a coupling matrix, let $\pi$ be a partition of $\{1,\ldots,N\}$, and let $\psi$ be a state that is a product over $\pi$. We have
\begin{equation}
\label{e.block.bound}
\la \psi, H(K) \psi \ra \le \lprod(H(K)) + \frac 3 2 \sum_{S \in \pi} |S| \, \|K^S\|_{\op}.
\end{equation}
\end{proposition}

\begin{proof}
For all $i$ and $a$, we set $x_i^a := \la \psi, \si_i^a \psi \ra$, and we write $x_i := (x_i^1, x_i^2, x_i^3)$ and $x := (x_1, \ldots, x_N)$. We first observe that
\begin{equation}
\label{e.ball}
|x_i| \le 1 \quad \text{ for every } i.
\end{equation}
Indeed, for every $u = (u^1,u^2,u^3) \in \R^3$ such that $|u| = 1$, the sum over $a$ of $u^a \, \si_i^a$ is a Hermitian matrix whose square is the identity matrix, by \eqref{e.pauli.trace}. Its operator norm is thus equal to one, and therefore $u \cdot x_i \le 1$. Since $u$ is arbitrary, this proves \eqref{e.ball}.

Let $i$ and $j$ be two sites that belong to two different blocks of the partition $\pi$. The matrices $\si_i^a$ and $\si_j^b$ then act on two different factors of the tensor product over $S \in \pi$ of the spaces $(\C^2)^{\otimes S}$. Since $\psi$ is a tensor product of unit vectors of these spaces, we have
\begin{equation}
\label{e.factorize}
\la \psi, \si_i^a \si_j^b \, \psi \ra = \la \psi, \si_i^a \psi \ra \, \la \psi, \si_j^b \psi \ra = x_i^a \, x_j^b.
\end{equation}
We now split the sum over $i,j$ in the definition of $H(K)$ in \eqref{e.def.HK} according to whether $i$ and $j$ belong to the same block of $\pi$ or not. By the definition of $K^S$ in~\eqref{e.def.KS}, the terms such that $i$ and $j$ both belong to a given block $S$ add up to $H(K^S)$. By \eqref{e.factorize}, the terms such that $i$ and $j$ belong to different blocks contribute to $\la \psi, H(K) \psi \ra$ half of the sum of $x_i \cdot K_{ij} \, x_j$ over all such $i$ and $j$; and by \eqref{e.xKx} applied to $K$ and to each of the matrices $K^S$, this sum is equal to $x \cdot K x$ minus the sum over $S \in \pi$ of $x \cdot K^S x$. We have thus shown that
\begin{equation}
\label{e.block.identity}
\la \psi, H(K) \psi \ra = \frac 1 2 \, x \cdot K x + \sum_{S \in \pi} \Ll( \la \psi, H(K^S) \psi \ra - \frac 1 2 \, x \cdot K^S x \Rr) .
\end{equation}
By \eqref{e.ball} and Lemma~\ref{l.classical}, the first term on the right side of \eqref{e.block.identity} is at most $\lprod(H(K))$. In order to estimate the other terms, we fix a block $S \in \pi$, and we let $w$ be the family such that $w_i^a := \si_i^a \psi - x_i^a \, \psi$ if $i \in S$, and $w_i^a := 0$ otherwise. Since $x_i^a = \la \psi, \si_i^a \psi \ra$ is a real number, we have, for all $i,j \in S$ and all $a,b$,
\begin{equation}
\label{e.covariance}
\la w_i^a, w_j^b \ra = \la \si_i^a \psi, \si_j^b \psi \ra - x_i^a \, x_j^b.
\end{equation}
By \eqref{e.energy.quadratic}, \eqref{e.xKx} and the definition of $K^S$ in \eqref{e.def.KS}, this implies that
\begin{equation*}  
\la \psi, H(K^S) \psi \ra - \frac 1 2 \, x \cdot K^S x = Q_{K^S}(w,w).
\end{equation*}
Moreover, choosing $i = j$ and $a = b$ in \eqref{e.covariance}, we see that $\|w_i^a\|^2 = 1 - (x_i^a)^2 \le 1$ for all $i \in S$ and all $a$, and thus $\|w\|^2 \le 3 |S|$. By Lemma~\ref{l.quadratic} applied to the coupling matrix $K^S$, we obtain that
\begin{equation*}  
\Ll| \la \psi, H(K^S) \psi \ra - \frac 1 2 \, x \cdot K^S x \Rr| \le \frac{3 |S|}{2} \, \|K^S\|_{\op}.
\end{equation*}
Combining this with \eqref{e.block.identity} yields \eqref{e.block.bound}.
\end{proof}

\begin{proof}[Proof of Theorem~\ref{t.blocks}]
We fix integers $N \ge 2$ and $k \in \{1,\ldots,N\}$, and we recall that the quantity $\mcl M_k$ is defined in \eqref{e.def.Mk}. Let $\psi$ be a $k$-producible state, and let $\pi$ be a partition of $\{1,\ldots,N\}$ whose blocks all have at most $k$ elements and such that $\psi$ is a product over $\pi$. Every block $S \in \pi$ is contained in a subset of $\{1,\ldots,N\}$ with $k$ elements, so by \eqref{e.norm.KS}, we have $\|J^S\|_{\op} \le \mcl M_k$. Since the cardinalities of the blocks of $\pi$ add up to $N$, Proposition~\ref{p.blocks} applied with $K = J$ yields
\begin{equation*}  
\la \psi, H_N \psi \ra \le \lprod(H_N) + \frac{3 N}{2} \, \mcl M_k.
\end{equation*}
Taking the maximum over all $k$-producible states $\psi$, and recalling the definition of $\lpk{k}$ in \eqref{e.def.lpk}, we obtain that
\begin{equation}
\label{e.blocks.deterministic}
\lpk{k}(H_N) \le \lprod(H_N) + \frac{3 N}{2} \, \mcl M_k.
\end{equation}
By Lemma~\ref{l.norm}, with probability at least $1 - 2 (k/(eN))^k$, the quantity $\mcl M_k$ is smaller than $24 \sqrt{(k/N) \log (eN/k)}$, and \eqref{e.blocks} then follows from \eqref{e.blocks.deterministic}.
\end{proof}

\begin{proof}[Proof of Corollary~\ref{c.depth}]
Let $c > 0$ be as in the statement of the corollary, and let $C_1 < +\infty$ be such that, for every integer $N \ge 2$,
\begin{equation}
\label{e.main.again}
\P \Ll[ \lmax(H_N) \ge \lprod(H_N) + cN \Rr] \ge 1 - C_1 e^{-N}.
\end{equation}
The mapping $\rho \mapsto \rho \log(e/\rho)$ is nondecreasing on $(0,1]$, and it tends to zero as $\rho$ tends to zero. We can therefore fix $\de \in (0,1]$ such that
\begin{equation}
\label{e.def.delta}
36 \sqrt{\rho \log \Ll( \frac e \rho \Rr)} \le \frac c 2 \qquad \text{ for every } \rho \in (0,\de].
\end{equation}
Let $N \ge 2$ be an integer. If $\de N < 1$, then there is no integer in the interval $[1,\de N]$, and there is nothing to prove. Otherwise, we let $k_0$ be the integer part of $\de N$, so that $k_0 \in \{1,\ldots,N\}$ and $\de N/2 \le k_0 \le \de N$. By Theorem~\ref{t.blocks} and \eqref{e.def.delta} with $\rho = k_0/N$, we have
\begin{equation*}  
\P \Ll[ \lpk{k_0}(H_N) \le \lprod(H_N) + \frac{cN}{2} \Rr] \ge 1 - 2 \Ll( \frac{k_0}{eN} \Rr)^{k_0} \ge 1 - 2 e^{-\frac{\de N}{2}}.
\end{equation*}
On the intersection of this event and of the event in \eqref{e.main.again}, we have
\begin{equation*}  
\lpk{k_0}(H_N) \le \lprod(H_N) + \frac{cN}{2} \le \lmax(H_N) - \frac{cN}{2},
\end{equation*}
and by the monotonicity property in \eqref{e.monotone}, the inequality \eqref{e.depth} then holds for every integer $k \in [1,k_0]$, that is, for every integer $k \in [1,\de N]$. The probability of this intersection is at least
\begin{equation*}  
1 - C_1 e^{-N} - 2 e^{-\frac{\de N}{2}} \ge 1 - (C_1 + 2) \, e^{-\frac{\de N}{2}}.
\end{equation*}
The corollary thus holds with $C := \max(C_1 + 2, 2/\de)$.
\end{proof}

\medskip

\small

\end{document}